\documentclass[12pt,oneside,reqno]{amsart}
\usepackage[top=35mm, bottom=35mm, left=35mm, right=35mm]{geometry}
\usepackage{amsfonts,amssymb,amsmath,amsthm,amsxtra}
\usepackage[T1]{fontenc}
\usepackage[utf8]{inputenc}
\usepackage{bm}
\usepackage{xparse}
\usepackage{mathtools}
\usepackage{dsfont}
\usepackage{bbm}
\usepackage{mathrsfs}
\usepackage{enumitem}
\usepackage{tikz}
\usepackage{comment}
\usepackage{stmaryrd}

\usepackage{multirow}

\usepackage{graphics}
\usepackage{color}
\usepackage[unicode,hidelinks,bookmarks]{hyperref}
\hypersetup{
colorlinks=true,
citecolor=[rgb]{0,0,0.8},
linkcolor=[rgb]{0.89,0.02,0.17},
urlcolor=[rgb]{0,0,0.75},
pdfpagemode=UseNone,
pdfstartview=FitH,
pdfdisplaydoctitle=true,
pdftitle={Nilpotent polynomial Radon averages and pointwise ergodic theorems: research announcement},
pdfauthor={Ionescu, Magyar, Mirek, Szarek},
pdflang=en-US
}

\numberwithin{equation}{section}

\newtheorem*{question}{Question}

\newtheorem*{MT}{Main Theorem}

\theoremstyle{definition}

\newcommand{\ZZ}{\mathbb{Z}}

\usepackage{stackengine,scalerel}

\usepackage{scalerel,stackengine}
\stackMath
\newcommand\reallywidehat[1]{%
\savestack{\tmpbox}{\stretchto{%
  \scaleto{%
    \scalerel*[\widthof{\ensuremath{#1}}]{\kern-.7pt\bigwedge\kern-.7pt}%
    {\rule[-\textheight/2]{1.5ex}{\textheight}}
  }{\textheight}%
}{0.9ex}}%
\stackon[2.25pt]{#1}{\tmpbox}%
}

\newcommand*{\DMO}[1]{\expandafter\DeclareMathOperator\csname #1\endcsname {#1}}
\DMO{ord}
\DMO{supp}
\DMO{Sym}
\DMO{cl}
\DMO{lcm}
\DMO{dist}
\DMO{tr}
\DMO{diam}
\DMO{Log}

\DeclarePairedDelimiterX\spr[2]{\langle}{\rangle}{#1,#2}

\DeclarePairedDelimiterX\Set[2]{\{}{\}}{#1\colon #2}
\DeclarePairedDelimiterX\Seq[1]{(}{)}{#1}

\begin{document}
\title[Nilpotent polynomial Radon averages]{Nilpotent polynomial Radon averages and pointwise ergodic theorems}

\author{Alexandru D. Ionescu}
\address{Princeton University}
\email{aionescu@math.princeton.edu}

\author{{\'A}kos Magyar}
\address{University of Georgia -- Athens}
\email{magyar@math.uga.edu}

\author{Mariusz  Mirek }
\address{Rutgers University (USA)
\&
Instytut Matematyczny, Uniwersytet Wroc{\l}awski (Poland)}
\email{mariusz.mirek@rutgers.edu}

\author{Tomasz Z. Szarek}
\address{University of Georgia -- Athens (USA)
\&
Instytut Matematyczny, Uniwersytet Wroc{\l}awski (Poland)}
\email{tzszarek@uga.edu}

\begin{abstract}
We announce a pointwise convergence theorem for the linear ergodic Radon averages along polynomial sequences considered by Bergelson and Leibman, valid for measure-preserving actions of arbitrary nilpotent groups.
\end{abstract}

\date{\today}

\maketitle

\setcounter{tocdepth}{1}

A central open problem in pointwise ergodic theory, posed by Bergelson and Leibman \cite{BeLe}, can be stated as follows:
\begin{question}\label{BMSW-conj}
Let $d\in\ZZ_+:=\{1, 2,\ldots\}$, and let $P=(P_1,\ldots,P_d):\ZZ\to\ZZ^d$ be a polynomial mapping whose components have integer coefficients. Let $\mathcal T=\{T_1,\ldots,T_d\}$ be a family of invertible measure-preserving transformations of a probability space $(X,\mathcal{B}(X),\mu)$, and suppose that they generate a nilpotent group. Is it true that, for every $f\in L^\infty(X)$, the ergodic Radon averages
\[
A_{N;X,\mathcal T}^{P}f(x)
:=
\frac{1}{N}\sum_{n=1}^N
f\bigl(T_1^{P_1(n)}\cdots T_d^{P_d(n)}x\bigr),
\qquad N\in\ZZ_+,
\]
converge as $N\to\infty$ for $\mu$-almost every $x\in X$?
\end{question}

Norm convergence was established by Bergelson and Leibman in \cite{BeLe}, while the question of pointwise convergence remained open. We began working on this problem in 2015, which led to an affirmative answer in \cite{IMMS} for transformations generating nilpotent groups of step two.

In early 2022, we began working intensively on the general problem. Along the way, we established the result for transformations generating nilpotent groups of steps three and four. These results were announced by the last two authors in several talks. In the summer of 2025, we made a breakthrough that allowed us to complete the argument in the general case. Our main theorem is the following:

\begin{MT}
The question of Bergelson and Leibman has an affirmative answer for every $d\in\ZZ_+$, every polynomial mapping $P:\ZZ\to\ZZ^d$ with integer coefficients, and every family $\mathcal T=\{T_1,\ldots,T_d\}$ of invertible measure-preserving transformations   of a probability space $(X,\mathcal{B}(X),\mu)$, provided that these transformations generate a nilpotent group.
\end{MT}

This theorem is a far-reaching generalization of Bourgain's celebrated polynomial pointwise ergodic theorem \cite{B3}. To prove the Main Theorem, we developed a robust nilpotent circle method that uses a new nilpotent analogue of Weyl's inequality to control the exponential sums arising in this problem.

We expect to make the full manuscript available within the next few weeks. We developed all the mathematical arguments without AI and have decided to complete the project entirely through our own efforts. Normally, we would wait until the full manuscript was ready before announcing the result, but the present circumstances have led us to issue this short announcement.



\begin{thebibliography}{999}


\bibitem{BeLe} \textsc{V. Bergelson, A. Leibman}. 
\newblock {A nilpotent Roth theorem.}
\newblock {Invent. Math. {\bf 147} (2002), 429--470.}



\bibitem{B3} \textsc{J. Bourgain.}
\newblock{Pointwise ergodic theorems for arithmetic sets. With an appendix by the author, H. Furstenberg, Y. Katznelson, and D.S. Ornstein.}
\newblock {{Inst. Hautes Etudes Sci. Publ. Math.} {\bf 69} (1989), pp. 5--45.}


\bibitem{IMMS} \textsc{A.D. Ionescu, {\'A}. Magyar, M. Mirek, T.Z. Szarek.}
\newblock {Polynomial averages and pointwise ergodic theorems on nilpotent groups.}
\newblock {Invent. Math. {\bf 231}, (2023), pp. 1023--1140.}


\end{thebibliography}
\end{document}